\documentclass[11pt,leqno,tikz]{amsart}
\usepackage{stmaryrd}
\usepackage{amsmath, amsfonts, amsthm, amssymb, graphicx, amscd}
\usepackage{float,epsf,subfigure}
\usepackage{epsfig}
\usepackage{epstopdf}
\usepackage{tikz-cd}
\usepackage[all,cmtip]{xy}
\usepackage{hyperref}
\usepackage{algorithm}
\usepackage{algorithmic}
\usepackage[OT2,T1]{fontenc}
\usepackage{multirow, makecell}
\usepackage[pagewise]{lineno}

\DeclareSymbolFont{cyrletters}{OT2}{wncyr}{m}{n} \DeclareMathSymbol{\Sha}{\mathalpha}{cyrletters}{"58}

\theoremstyle{plain}
\newtheorem{theorem}{Theorem}[section]
\newtheorem{lemma}[theorem]{Lemma}
\newtheorem{proposition}[theorem]{Proposition}

\newtheorem{corollary}[theorem]{Corollary}

\theoremstyle{definition}
\newtheorem{definition}{Definition}[section]

\theoremstyle{definition}
\newtheorem{remark}[theorem]{Remark}

\theoremstyle{definition}

\newcommand{\br}{\mathbb{R}}

\newcommand{\bz}{\mathbb{Z}}

\newcommand{\co}{\mathcal{O}}

\newcommand{\fa}{\mathfrak{a}}

\newcommand{\fm}{\mathfrak{m}}
\newcommand{\fp}{\mathfrak{p}}

\newcommand{\Cl}{\operatorname{Cl}}

\newcommand{\Cov}{\operatorname{Covol}}

\newcommand{\Div}{\operatorname{div}}

\newcommand{\vol}{\operatorname{vol}}

\newcommand{\ra}{\rightarrow}

\numberwithin{equation}{section}
\allowdisplaybreaks[4] \footskip=15pt

\begin{document}
\title[On the Drinfeld modules with global minimal equations]{On the Drinfeld modules with global minimal equations\footnotemark[1]}

\author{Haoyu Ran}
\address{School of Mathematics\\ Nanjing University\\ Nanjing 210093, China}
\email{haoyuran@smail.nju.edu.cn}

\author{Chuangxun Cheng}
\address{School of Mathematics\\ Nanjing University\\ Nanjing 210093, China}
\email{cxcheng@nju.edu.cn}

\keywords{Drinfeld module, minimal equation, global minimal equation, zeta-function, partial zeta-function}
\subjclass[2010]{}

\begin{abstract}
Let $K$ be a finite separable extension of $\mathbb{F}_q(T)$,
and let $S$ be a finite set of places of $K$ containing all
places above infinity. In this paper, we investigate the existence and
asymptotic distribution of global minimal equations of
Drinfeld modules over $K$. To a rank-$r$ Drinfeld module $\phi$ over $K$, we attach an $S$-Drinfeld class $\overline{\fa}_{\phi/K}$ in the $S$-class group of $K$ and show that the triviality of $\overline{\fa}_{\phi/K}$ is equivalent to the existence of an $S$-global minimal equation for $\phi/K$. If $(q,r)\neq(2,1)$, we define an asymptotic density of rank $r$ Drinfeld modules admitting $S$-global minimal equation and show that the density is
\[
\frac{\zeta_{K,S}(\mathfrak C_0,B_r)}{\zeta_{K,S}(B_r)},
\qquad
B_r=\sum_{i=1}^r(q^i-1),
\]
where $\zeta_{K,S}(s)$ is the $S$-zeta function and $\zeta_{K,S}(\mathfrak C,s)$ is the partial $S$-zeta function of the trivial ideal class $\mathfrak C_0$. For Drinfeld modules of rank $r\geq 2$, we establish asymptotic equidistribution of $S$-Drinfeld
classes among $K$-isomorphism classes with respect to
a weighted-projective height, subject to a natural
congruence condition on the height.
Each admissible class has density $\delta/h_{K,S}$,
where $\delta$ is the greatest common divisor of
the degrees of places in $S$ and $h_{K,S}$ is the
$S$-class number of $K$.

\end{abstract}

\maketitle

\section{Introduction}
In this paper we study global minimal equations of Drinfeld modules over global function fields and prove results analogous to those for elliptic curves over number fields. Let $F$ be a number field. Each elliptic curve $E/F$ is associated with a certain ideal class of $F$ whose triviality is a necessary and sufficient condition for $E$ to have a global minimal Weierstrass equation. In particular, if $F$ has class number $1$, then there exists a global minimal Weierstrass equation for every elliptic curve $E/F$ (cf. \cite{Setzer, Tate}). In \cite{Silverman}, motivated by Fr\"ohlich's results \cite{Froh1, Froh2} on the integral basis problem for finite extensions of number fields, Silverman showed that if $F$ has class number greater than $1$, then there exists an elliptic curve $E/F$ which does not have a global minimal Weierstrass equation. The existence result has been strengthened and the asymptotic density of elliptic curves having a global minimal Weierstrass equation has been computed by Bekyel \cite{Bekyel0,Bekyel}. 

Let $A=\mathbb F_q[T]$, $K$ be a finite separable extension of $\mathbb F_q(T)$. In \cite{Jeon}, Jeon defined the notion of global minimal equations for Drinfeld modules of rank $2$ over $K$ and obtained results similar to Silverman's by introducing the minimal discriminant of a Drinfeld module. The main results of \cite{Jeon} hold true for general rank $r$ Drinfeld modules with small modifications. In this paper, we study $S$-global minimal equations of Drinfeld modules of arbitrary rank over $K$, and compute an asymptotic density of rank $r$ Drinfeld modules having an $S$-global minimal equation and an asymptotic density of isomorphism classes of rank $r$ Drinfeld modules having an $S$-global minimal equation. In what follows, we set up the notation for this paper, recap the basic concepts of Drinfeld modules, and present the main results in detail.

\subsection{Notation and convention}
In this paper, $q$ is a power of a prime number $p$, $\mathbb F_q$ is the finite field with $q$ elements, $A=\mathbb F_q[T]$ is the polynomial ring, $k=\mathbb F_q(T)$ is the fraction field of $A$. Let $\infty$ denote the place of $k$ defined by the valuation at $1/T$. 

Let $K/k$ be a finite separable extension with constant field $F_K$ and denote by $Q$ the cardinality of $F_K$. Let $X$ be the smooth projective curve over $F_K$ with function field $K$; denote by $g$ the genus of $X$. We identify a place $P$ with its associated prime divisor, and to each place $P$ we associate its normalized discrete valuation 
\[
v_P : K^{\times} \to \mathbb{Z} \cup \{\infty \}.
\]

Let $\mathcal{S}_K$ be the set of places of $K$. For $P\in \mathcal{S}_K$, let $K_P$ denote the completion of $K$ at $P$ and $\mathcal O_P$ denote its valuation ring. Denote by $\kappa(P)$ the residue field and let $d_P:=[\kappa(P):F_K]$ be the degree of $P$. 

Let $S\subset \mathcal{S}_K$ be a finite set which is always assumed to contain all places of $K$ lying above $\infty$.
Let 
\[
\mathcal O_{K,S}=\{x\in K:	\forall P \in \mathcal{S}_K - S,v_P(x)\geq0\}
\]
denote the ring of $S$-integers. 

A nonzero ideal $\fa $ of $ \mathcal O_{K,S}$ is called an \textit{$S$-integral ideal}. A divisor $D=\sum_{P \in \mathcal{S}_K-S } a_P P$ supported outside $S$ is called \textit{$S$-effective} if $a_P \ge 0 $ for all $P \in \mathcal{S}_K -S$. Let $\deg D: = \sum_{P \in \mathcal{S}_K } a_P d_P$ denote the degree of $D$.

For $a\in K^\times$, define its principal $S$-divisor to be $(a)_S=\sum_{P \in \mathcal{S}_K-S}v_P(a)P$. For a divisor supported outside $S$, its class in the quotient by principal $S$-divisors is called its \textit{$S$-divisor class}. Denote by $\operatorname{Cl}_S(K)$ the $S$-class group of $K$ and by $h_{K,S}$ the $S$-class number of $K$.

For $\mathfrak C\in\Cl_S(K)$, the \emph{partial $S$-zeta function} is defined by
\[
\zeta_{K,S}(\mathfrak C,s):=\sum_{\substack{D\  S\text{-effective} \\ [D]=\mathfrak C}} Q^{-s\deg D }.
\]
The \emph{$S$-zeta function} of $\mathcal O_{K,S}$ is defined by 
\[
\zeta_{K,S}(s):=\sum_{\mathfrak C\in\Cl_S(K)}\zeta_{K,S}(\mathfrak C,s)=\prod_{P \in \mathcal{S}_K-S } (1-Q^{-sd_P })^{-1}.
\]

\subsection{Drinfeld modules}\label{sec:preliminary}
We recall the basic definitions and facts about Drinfeld modules used throughout the paper. For more information we refer to \cite{Papikian, Poonen}.

Let $R$ be an $A$-algebra and $R\{\tau\}$ be the noncommutative ring in one variable $\tau$ with commutation relation $\tau u=u^q\tau$ for all $u\in R$. Let $\iota:A\rightarrow R$ be the structure morphism.

\begin{definition}\label{def:drinfeld-module}
  A \emph{Drinfeld module over $R$} is a homomorphism $\phi:A\rightarrow R\{\tau\}$ ($a\mapsto \phi_a$) of $\mathbb F_q$-algebras, such that
  \begin{enumerate}
    \item the constant term of $\phi_a$ is $\iota(a)$;
    \item for some $a\in A$, $\phi_a\ne \iota(a)$;
    \item for all nonzero $a\in A$, the leading coefficient of $\phi_a$ is invertible in $R$.
  \end{enumerate}
  
\end{definition}

If $R$ is a field, then there exists a positive integer $r$ with 
$$\deg_\tau \phi_a=r\cdot\deg a, \text{ for all nonzero }a\in A.$$ 
This integer $r$ is called the \emph{rank} of $\phi$.

Let $\phi$ and $\psi$ be two Drinfeld modules over $R$. By a \emph{homomorphism} $u:\phi\rightarrow \psi$, we mean an element $u\in R\{\tau\}$ such that 
$$u\phi_a=\psi_a u,\ \ \ \text{for all }a\in A.$$
A homomorphism $u$ is called an \emph{isomorphism} if $u\in R^\times$. 

From the definition, a rank $r$ Drinfeld module $\phi$ is determined by $\phi_T$, which is a polynomial of degree $r$ in $R\{\tau\}$. Write $\phi_T$ as 
$$\phi_T=\iota(T)+g_1\tau+g_2\tau^2+\cdots+g_r\tau^r,\ \ \ g_i\in R,\ g_r\ne 0.$$
If $u:\phi\ra\psi$ is an isomorphism of Drinfeld modules over $R$, then
\begin{equation}\label{eq:phiu}
  \psi_T=\iota(T)+u^{1-q}g_1\tau+u^{1-q^2}g_2\tau^2+\cdots+u^{1-q^r}g_r\tau^r,
\end{equation}
and we write $\psi=u\phi u^{-1}$.

\subsection{Main results}
We start with the following definition.
\begin{definition}
Let $\phi$ be a rank $r$ Drinfeld module over $K$. 
\begin{enumerate}
\item Let $P\in \mathcal{S}_K$. For a Drinfeld module $\psi$ which is isomorphic to $\phi$ over $K$, the equation $\psi_T=\iota(T)+h_1\tau+\cdots+h_r\tau^r$ is called a \emph{minimal equation for $\phi$ at $P$} if $h_1,\dots,h_r\in\mathcal O_{K,P}$ and $v_P(h_r)$ is minimal subject to this condition.
\item An equation as in (1) is called an \emph{$S$-global minimal equation} for $\phi$ over $K$ if for all $P\in \mathcal{S}_K- S$, it is a minimal equation for $\phi$ at $P$.
\end{enumerate}
\end{definition}

Let $\phi$ be a rank $r$ Drinfeld module over $K$ with $\phi_T=\iota(T)+g_1\tau+\cdots+g_r\tau^r$. For each $P\in \mathcal{S}_K-S$, choose $u_P\in K_P^\times$ such that
\[
\iota(T)+u_P^{1-q}g_1\tau+\cdots+u_P^{1-q^r}g_r\tau^r
\]
is a minimal equation for $\phi$ at $P$. The exponent $v_P(u_P)$ is independent of the choices (see Remark \ref{remark:lc}), and $u_P$ can be taken to be $1$ for all but finitely many $P$. The \emph{$S$-Drinfeld divisor} of $\phi$ over $K$ is the divisor
\[
\fa_{\phi/K}:=-\sum_{P\in \mathcal{S}_K- S}v_P(u_P)P,
\]
and the \emph{$S$-Drinfeld class} $\overline{\fa}_{\phi/K}$ of $\phi$ over $K$ is the class of $\fa_{\phi/K}$ in $\Cl_S(K)$. The class $\overline{\fa}_{\phi/K}$ depends only on the $K$-isomorphism class of $\phi$. Moreover, $\overline{\fa}_{\phi/K}$ is trivial if and only if $\phi$ admits an $S$-global minimal equation over $K$ (cf. Theorem \ref{discthm}). 

\subsubsection{The asymptotic equation density}
For each $P\in \mathcal{S}_K$, normalize the absolute value by $|a|_P=Q^{-d_P v_P(a)}$. For $g_1,\dots,g_r\in\mathcal O_{K,S}$, let
\[
H([g_1,\dots,g_r,1])=\prod_{P\in \mathcal{S}_K}\max\{|g_1|_P,\dots,|g_r|_P,1\}
\]
be the height function. For $\mathfrak C\in\Cl_S(K)$ and $t\in\br$, let $N_r(\mathfrak C,t)$ be the number of $r$-tuples $(g_1,\dots,g_r)\in\mathcal O_{K,S}^r$ such that $g_r\ne 0$, $H([g_1,\dots,g_r,1])\le t$, and the rank $r$ Drinfeld module $\phi$ over $K$ determined by $\phi_T=\iota(T)+g_1\tau+\cdots+g_r\tau^r$ has $S$-Drinfeld class $\mathfrak C$. Let $D_r(t)=\sum_{\mathfrak C\in\Cl_S(K)}N_r(\mathfrak C,t)$. The \emph{asymptotic equation density} of the class $\mathfrak C$ is defined to be
\[
\rho_r^{\mathrm{eq}}(\mathfrak C):=\lim_{t\to\infty}\frac{N_r(\mathfrak C,t)}{D_r(t)}
\]
if the limit exists. We have the following result.

\begin{theorem}\label{thm:main}
Let  $K$ be a finite separable extension of
$\mathbb F_q(T)$ and $S$ be a finite set of places of $K$ containing all places above $\infty$. Fix an
integer $r\ge 1$.
\begin{enumerate}
\item Assume that $(q,r)\ne(2,1)$. Then every rank $r$ Drinfeld module over $K$
has an $S$-global minimal equation if and only if the $S$-class number of
$K$ is one. In the exceptional case $(q,r)=(2,1)$, every rank-one Drinfeld
module over $K$ has an $S$-global minimal equation.

\item Assume that $(q,r)\ne(2,1)$. For every $S$-divisor class $\mathfrak C$ of $K$, the asymptotic equation density $\rho_r^{\mathrm{eq}}(\mathfrak C)$  exists and
\[
\rho_r^{\mathrm{eq}}(\mathfrak C)
=\frac{\zeta_{K,S}(\mathfrak C^{-1},B_r)}{\zeta_{K,S}(B_r)},
\]
where $B_r=\sum_{i=1}^r(q^i-1)$. In particular, if $\mathfrak C_0$ is the trivial $S$-divisor class, then the
asymptotic density of rank $r$ Drinfeld module equations with $S$-integral
coefficients that admit an $S$-global minimal equation is
\[
\rho_r^{\mathrm{eq}}(\mathfrak C_0)
=\frac{\zeta_{K,S}(\mathfrak C_0,B_r)}{\zeta_{K,S}(B_r)}.
\]
\end{enumerate}
\end{theorem}

The distribution of the asymptotic density appearing in the formula of Theorem~\ref{thm:main} is not uniform in general (cf. Remark \ref{remark:notuni}). The reason is that in Theorem \ref{thm:main} (2), we are counting the number of Drinfeld module equations parameterized by $r$-tuples. However, after passing from equations to isomorphism classes and counting inside the stack of weighted projective spaces by using the idea of \cite{Phillips}, the contribution of the different classes becomes asymptotically equidistributed (cf. Theorem~\ref{thm:main2} below). 

\subsubsection{The asymptotic isomorphism-class density}\label{subsubsec:isodensity}
Let $r\ge 2$. Fix a place $P_\infty\in S$ above $\infty$, and put $ v_{\infty} = v_{P_{\infty}} $, $d_\infty=d_{P_\infty}$. For a rank $r$ Drinfeld module $\phi$ over $K$ determined by $\phi_T=\iota(T)+g_1\tau+\cdots+g_r\tau^r$, the \emph{weighted height} of $\phi$ is
\[
\operatorname{ht}_{\mathbf w_r}(\phi)
=-\sum_{P\in \mathcal{S}_K}d_P\min_{1\le i\le r}\left\lfloor\frac{v_P(g_i)}{q^i-1}\right\rfloor,
\qquad
\mathbf w_r=(q-1,\dots,q^r-1).\]
This is a special case of \cite[Definition 2.3.1]{Phillips}. For a number $b$, let $N_r^{\mathrm{iso}}(b)$ be the number of $K$-isomorphism classes of rank $r$ Drinfeld modules over $K$ with $\operatorname{ht}_{\mathbf w_r}(\phi)=b$, and let $N_{r,S}^{\mathrm{iso}}(\mathfrak C,b)$ be the number of such classes with $S$-Drinfeld class $\mathfrak C$. Put $\delta=\gcd\{d_v:v\in S\}$, and let $\deg_S:\Cl_S(K)\ra\bz/\delta\bz$ be the surjective degree map induced by the degree of divisors (cf. equation \eqref{eq:degS-map}). 

For $\mathfrak C\in\Cl_S(K)$, the \emph{asymptotic isomorphism-class density} of the class $\mathfrak C$ is defined to be
\[
\rho_r^{\mathrm{iso}}(\mathfrak C)
:=\lim_{\substack{b\to\infty\\ b\equiv\deg_S(\mathfrak C)\pmod{\delta}}}
\frac{N_{r,S}^{\mathrm{iso}}(\mathfrak C,b)}{N_r^{\mathrm{iso}}(b)}
\]
if the limit exists. We have the following result.

\begin{theorem}\label{thm:main2}
Let $r\ge 2$ and $\mathfrak C\in\Cl_S(K)$. If $b\not\equiv\deg_S(\mathfrak C)\pmod{\delta}$, then $N_{r,S}^{\mathrm{iso}}(\mathfrak C,b)=0$. If $b\equiv\deg_S(\mathfrak C)\pmod{\delta}$, the asymptotic isomorphism-class density of $\mathfrak C$ exists and
\[
\rho_r^{\mathrm{iso}}(\mathfrak C)=\frac{\delta}{h_{K,S}}.\]
\end{theorem}

The content of the paper is as follows. In Section \ref{sec:local} we study local minimal equations. In Section \ref{sec:global} we introduce $S$-Drinfeld class, study $S$-global minimal equations, and prove part (1) of Theorem \ref{thm:main}. In Sections \ref{sec:density} and \ref{sec:iso}, we prove Theorem \ref{thm:main}(2) and Theorem \ref{thm:main2} respectively.

\section{Minimal equation: the local case}\label{sec:local}
In this part, we fix the following setting:
\begin{itemize}
  \item $\mathcal O$ is an $A$-algebra, which is also a discrete valuation ring. Denote by $v$ the normalized valuation, $\varpi$ a fixed uniformizer.
  \item $\fm$ is the maximal ideal of $\mathcal O$ and $ F=\mathcal O/\fm$.
  \item $L$ is the fraction field of $\mathcal O$.
  \item $\phi$ is a Drinfeld module over $L$ of rank $r\ge 1$. 
\end{itemize}

\begin{definition}
  \begin{enumerate}
    \item We say that $\phi$ has \emph{good reduction} if $\phi$ is isomorphic over $L$ to a Drinfeld module over $\mathcal O$, i.e. if after replacing $\phi$ by an isomorphic Drinfeld module over $L$, for all nonzero $a \in A$ the coefficients of $\phi_a$ are in $\mathcal O$ and the leading coefficient of $\phi_a$ is in $\mathcal O^\times$.
    \item We say that $\phi$ has \emph{stable reduction} if after replacing $\phi$ by an isomorphic Drinfeld module over $L$, all the $\phi_a$ have coefficients in $\mathcal O$, and $a\mapsto (\phi_a\mod{\fm})$ is a Drinfeld module over $F$ of positive rank.
    \item For a Drinfeld module $\psi$ which is isomorphic to $\phi$ over $L$, the equation $\psi_T=\iota(T)+g_1\tau+\cdots +g_r\tau^r$ is called a \emph{minimal equation} for $\phi$ over $L$ if 
        \begin{enumerate}
          \item $g_1,\ \dots,\ g_r\in \mathcal O$,
          \item $v(g_r)$ is minimal subject to the above condition.
        \end{enumerate}
  \end{enumerate}
\end{definition}

\begin{remark}
  From the definition, it is easy to see that $\phi$ has good reduction if and only if it has a minimal equation such that the leading coefficient has valuation zero. 
  
  From equation \eqref{eq:phiu}, one may show that every Drinfeld module $\phi$ over $L$ of rank $r\ge 1$ has potentially stable reduction, i.e. there exists a finite ramified extension $L'$ of $L$ such that $\phi$ over $L'$ has stable reduction. See for example \cite[Theorem 4.2]{Poonen}.
\end{remark}

\begin{remark}
Since $v$ is a discrete valuation, every Drinfeld module over $L$ has a minimal equation.  Let $u\in L^\times$ be an isomorphism from $\phi$ to $\psi$. If 
  $$\phi_T=\iota(T)+g_1\tau+g_2\tau^2+\cdots+g_r\tau^r,$$
  then 
  $$\psi_T=\iota(T)+u^{1-q}g_1\tau+u^{1-q^2}g_2\tau^2+\cdots+u^{1-q^r}g_r\tau^r.$$
  We conclude that if $g_1,\ \dots,\ g_r\in \mathcal O$, then $\phi_T$ is a minimal equation for $\phi$ if and only if 
  $$v(g_i)<q^i-1, \ \ \ \text{for some }i\in\{1,\ \dots,\ r\}.$$
\end{remark}

\begin{remark}\label{remark:lc}
  Let $\phi_T=\iota(T)+g_1\tau+\cdots+g_{r-1}\tau^{r-1}+g_r\tau^r$ and $\psi_T=\iota(T)+h_1\tau+\cdots+h_{r-1}\tau^{r-1}+h_r\tau^r.$ If $\phi_T$ and $\psi_T$ are minimal equations for the same Drinfeld module over $L$, then there exists $u\in \mathcal O^\times$ such that $g_i=u^{q^i-1}h_i$ for all $1\le i\le r$. In particular, the leading coefficient of the minimal equations for a rank $r$ Drinfeld module over $L$ is unique up to $(\mathcal O^\times)^{q^r-1}$.
\end{remark}

Let $\Omega_L$ be the subset of $\mathcal O^r$ consisting of tuples $(g_1,\ ...,\ g_r)$ with $g_r\ne 0$.  Each $(g_1,\ ...,\ g_r)\in \Omega_L$ determines a rank $r$ Drinfeld module $\phi$ over $L$ with $\phi_T=\iota(T)+g_1\tau+\cdots+g_r\tau^r.$ Let $u\in L^\times$ such that $u\phi_Tu^{-1}=\iota(T)+u^{1-q}g_1\tau+\cdots+u^{1-q^r}g_r\tau^r$ is minimal for $\phi$ over $L$. Then $v(u)$ is a non-negative integer independent of the choice of the minimalizing scalar $u$ for the given equation. Define map
\begin{equation*}
  \begin{split}
    f:\Omega_L&\ra \mathbb Z_{\ge 0} \cup \{\infty\} \\
    (g_1,\ \dots,\ g_r)&\mapsto v(u),
  \end{split}
\end{equation*}
and consider $f$ as a map on $\co^r$ by setting $f(g_1,\ \dots,\ g_{r-1},\ 0)=\infty.$ For each $b\in \mathbb Z_{\ge 0}$, let $\pi_b$ be the natural projection
$$\co^r=\co\times\co\times \cdots\times \co \ra \prod_{i=1}^r \co/\fm^{(b+1)(q^i-1)}.$$
Let $C_b$ be the image of $f^{-1}(b)$ under the map $\pi_b$.

\begin{proposition}
	\label{funcf}
  Let $(g_1,\ \dots,\ g_r)\in\Omega_L$. Then $f(g_1,\ \dots,\ g_r)=b$ if and only if $\pi_b(g_1,\ \dots,\ g_r)\in C_b$.
\end{proposition}

\begin{proof}
  The only if part is trivial. For the other direction, we show that for $(h_1,\dots,h_r) \in \Omega_L$, if $f(g_1,\ \dots,\ g_r)=b$, and $g_i\equiv h_i\pmod{\fm^{(b+1)(q^i-1)}}$ for all $1\le i\le r$, then $f(h_1,\ \dots,\ h_r)=b$.
  
  Let $u\in L^\times$ such that $u\phi_Tu^{-1}=\iota(T)+u^{1-q}g_1\tau+\cdots+u^{1-q^r}g_r\tau^r$ is minimal for $\phi$ over $L$. Then $v(u)=b$ and $v(g_i)\ge b(q^i-1)$ for all $1\le i\le r$. The same $u$ transfers $(h_1,\ \dots,\ h_r)$ to $(u^{1-q}h_1,\ \dots,\ u^{1-q^r}h_r)$. As $g_i\equiv h_i\pmod{\fm^{(b+1)(q^i-1)}}$ for all $1\le i\le r$, $(u^{1-q}h_1,\ \dots,\ u^{1-q^r}h_r)\in \Omega_L $. 
  
  Suppose that $\iota(T)+u^{1-q}h_1\tau+\cdots+u^{1-q^r}h_r\tau^r$ is not minimal. Choose $u'\in L^\times$ such that $\iota(T)+(u'u)^{1-q}h_1\tau+\cdots+(u'u)^{1-q^r}h_r\tau^r$ is minimal. Then $v(u')=b'\ge 1$ and $v(h_i)\ge (b+b')(q^i-1)$ for all $1\le i\le r$. Therefore 
  $$v(g_i)\ge (b+1)(q^i-1) \text{ for all }1\le i\le r.$$
  The polynomial  $(\varpi u)\phi_T (\varpi u)^{-1}$ has integral coefficients and the valuation of its leading coefficient is strictly less than the valuation of $u^{1-q^r}g_r$. This contradicts the assumption. Therefore $\iota(T)+u^{1-q}h_1\tau+\cdots+u^{1-q^r}h_r\tau^r$ is minimal and $f(h_1,\ \dots,\ h_r)=b$.
\end{proof}

Assume that $F=\co/\fm$ is a finite field. Let $N_\fm$ be the cardinality of $F$. 

\begin{proposition}
  Let $c_b$ be the cardinality of $C_b$ for $b\in\bz_{\ge 0}$. Then 
  $$c_b=N_\fm^{B_r}-1, \text{ where } B_r := \sum_{i=1}^r (q^i-1) = q\frac{1-q^r}{1-q}-r.$$
\end{proposition}
\begin{proof}
  Let $(g_1,\ \dots,\ g_r)\in \Omega_L$. Then $f(g_1,\ \dots,\ g_r)=0$ if and only if $\phi_T=\iota(T)+g_1\tau+\cdots+g_r\tau^r$ is minimal, i.e.
  $$v(g_i)\ge 0\text{ for all }i,\ \ \ v(g_i)<q^i-1\text{ for at least one } i.$$
  Then one sees that the image of $\pi_0$ misses only one point $(0,\ \dots,\ 0)$. Therefore $c_0=N_\fm^{B_r}-1$.
  
  For $b\ge 1$, let $(g_1,\ \dots,\ g_r)\in \Omega_L$. Then $f(g_1,\ \dots,\ g_r)=b$ if and only if 
  $$f(\varpi^{b(1-q)}g_1,\ \dots,\ \varpi^{b(1-q^r)}g_r)=0.$$ This induces a bijection between $C_0$ and $C_b$ and the proposition follows.
\end{proof}

\section{Minimal equation: the global case}\label{sec:global} 
In this part, we fix the following setting:
\begin{itemize}
  \item $K$ is a finite separable extension of $k$ with genus $g$, $\mathcal O_K$ is the integral closure of $A$ in $K$, $\iota:A\ra K$ is the natural embedding.
  \item $F_K$ is the constant field of $K$, $Q=\# F_K$.
  \item $\mathcal{S}_K$ is a complete set of places of $K$, $S\subset \mathcal{S}_K$ is a finite subset containing all places of $K$ lying over $\infty$ of $A$. $\mathcal O_{K,S}$ is the ring of $S$-integers.
  \item For each $P\in \mathcal{S}_K$, denote by $K_P$ the completion of $K$ at $P$, denote the valuation ring of $K_P$ by $\mathcal O_{K,P}$. Let $\kappa(P)$ denote the residue field and $d_P=[\kappa(P):F_K]$ denote the degree of $P$. Choose a uniformizer $\pi_P$ of $\mathcal O_{K,P}$. Let $U_P=\mathcal O_{K,P}^\times$.
  \item $\phi$ is a Drinfeld module over $K$ of rank $r\ge 1$.
\end{itemize}

\begin{definition}\label{def:minimal} Let $P\in \mathcal{S}_K$ be a place of $K$.
  \begin{enumerate}
    \item We say that $\phi$ has \emph{good reduction at $P$} (resp. \emph{stable reduction at $P$}) if $\phi$ has good reduction (resp. stable reduction) as a Drinfeld module over $K_P$.
    \item For a Drinfeld module $\psi$ which is isomorphic to $\phi$ over $K$, the equation $\psi_T=\iota(T)+g_1\tau+\cdots +g_r\tau^r$ is called a \emph{minimal equation at $P$} for $\phi$ over $K$ if 
        \begin{enumerate}
          \item $g_1,\ \dots,\ g_r\in \mathcal O_{K,P}$,
          \item $v_P(g_r)$ is minimal subject to the above condition.
        \end{enumerate}
        
    An equation as above is called an \emph{$S$-global minimal equation} for $\phi$ over $K$ if it is simultaneously minimal for every $P\in \mathcal{S}_K-S$.
  \end{enumerate}
\end{definition}

\begin{proposition}\label{qr21}
	If $(q,r) = (2,1)$, every rank one Drinfeld module over $K$ has an $S$-global minimal equation.
\end{proposition}
\begin{proof}
	Write $\phi_T = \iota(T)+g\tau $, $g \in K^{\times}$. Since $q=2$, conjugation by $u=g$ gives 
	\[
	(g\phi g^{-1})_T = \iota(T)+ g^{1-2}g\tau = \iota(T)+\tau. 
	\]
	This equation is minimal at every place.
\end{proof}

In the rest of this paper, we assume that $(q,r) \neq (2,1)$. 

Let $g_{r,P}$ be the leading coefficient of a minimal equation for $\phi$ over $K$ at $P$. Define the \emph{$S$-minimal discriminant divisor} $\mathcal D_{\phi/K}$ of $\phi$ over $K$ by the formula
\begin{equation}
  \mathcal D_{\phi/K}=\sum_{P\in \mathcal{S}_K-S}v_P(g_{r,P})P.
\end{equation}
Note that if $\phi_T=\iota(T)+g_1\tau+\cdots +g_r\tau^r$, then for $P\in \mathcal{S}_K-S$ with $v_P(g_i)=0$ for all $1\le i\le r$, $\phi_T$ is already a minimal equation for $\phi$ at $P$. Hence for almost all $P$, $v_P(g_{r,P})=0$ and the sum is a finite sum. A Drinfeld module $\phi$ over $K$ has an $S$-global minimal equation over $K$ if and only if there is a Drinfeld module $\psi$ which is isomorphic to $\phi$ over $K$, such that the coefficients of $\psi_T$ are in $\mathcal O_{K,S}$ and the $S$-divisor of the leading coefficient of $\psi_T$ equals $\mathcal D_{\phi/K}$.

Let $J=J_K(S)$ be the group of $K$-ideles without $S$-components and $U\subset J$ be the subgroup with $P$-component $\mathcal O_{K,P}^\times$ for all $P \in \mathcal{S}_K-S$. The \emph{$S$-minimal discriminant} of $\phi$ over $K$ is the element $\Delta(\phi/K)\in J/U^{q^r-1}$ with the property that, for all $P\in \mathcal{S}_K-S$, the local component $\Delta(\phi/K)_P\in K_P^\times/U_P^{q^r-1}$ contains the leading coefficient of any minimal equation for $\phi$ over $K$ at $P$. It is well-defined by Remark \ref{remark:lc}. 

\begin{proposition}\label{prop:md}
  Let $\phi$ be a rank $r$ Drinfeld module over $K$. The $S$-minimal discriminant $\Delta(\phi/K)$ lies in $K^\times J^{q^r-1}/U^{q^r-1}$.
\end{proposition}
\begin{proof}
  Let $g_r$ be the leading coefficient of $\phi_T$. From the definition, for each $P$, there exists $u_P\in K_P^{\times}$ such that $\Delta(\phi/K)_P=u_P^{q^r-1}g_r$. Moreover, $u_P=1$ for almost all $P\in \mathcal{S}_K$. Let $u\in J$ be the idele with local components $u_P$ for $P\in \mathcal{S}_K-S$. Then $\Delta(\phi/K)\equiv g_r u^{q^r-1}\pmod{U^{q^r-1}}.$ The proposition follows.
\end{proof}

The $S$-minimal discriminant divisor is precisely the $S$-divisor associated with $\Delta(\phi/K)$. From Proposition \ref{prop:md}, the minimal discriminant divisor class is a $(q^r-1)$-th power in the $S$-divisor class group $\Cl_S(K)$. We could be more precise by introducing the Drinfeld class.

For the Drinfeld module $\phi$ over $K$ with $\phi_T=\iota(T)+g_1\tau+\cdots +g_r\tau^r$ and $P\in \mathcal{S}_K-S$, suppose that a minimal equation for $\phi$ at $P$ is given by $$\iota(T)+u_P^{1-q}g_1\tau+\cdots +u_P^{1-q^r}g_r\tau^r,$$
for some $u_P\in K_P^\times$. 

\begin{definition}\label{def:s-drinfeld}
  The \emph{$S$-Drinfeld divisor of $\phi$ over $K$} is the divisor
  $$\mathfrak{a}_{\phi/K}:= - \sum_{P\in \mathcal{S}_K-S }v_P(u_P)P.$$
  The \emph{$S$-Drinfeld class of $\phi$ over $K$} is the class of $\mathfrak a_{\phi/K}$ in $\Cl_S(K)$ and we denote it by $\overline \fa_{\phi/K}$.
\end{definition}

From the definition, we have
\begin{equation}\label{disc}
  \mathcal D_{\phi/K}=(g_r)_S+(q^r-1)\mathfrak{a}_{\phi/K}.
\end{equation}

The element $\overline \fa_{\phi/K}$ depends only on the isomorphism class of $\phi$ since $$\fa_{\phi/K}=\fa_{u\phi u^{-1}/K}-(u)_S.$$
From equation \eqref{disc}, the minimal discriminant divisor class is the $(q^r-1)$-th power of $\overline \fa_{\phi/K}$. In terms of ideles, consider the following natural maps
\begin{equation}
  \mu:\frac{K^\times J^{q^r-1}}{U^{q^r-1}}\twoheadrightarrow \frac{K^\times J^{q^r-1}}{K^\times U^{q^r-1}}\cong \frac{J^{q^r-1}}{(K^\times)^{q^r-1}U^{q^r-1}} \twoheadleftarrow \frac{J}{K^\times U}.
\end{equation}
Then it is easy to see that $\mu(\Delta_{\phi/K})=\overline\fa_{\phi/K}$.

\begin{theorem}\label{discthm}
  Let $\phi$ be a rank $r$ Drinfeld module over $K$. The following conditions are equivalent.
  \begin{enumerate}
    \item $\Delta_{\phi/K}\in K^\times U^{q^r-1}/U^{q^r-1}$;
    \item $\overline\fa_{\phi/K}$ is the trivial $S$-divisor class;
    \item $\phi$ has an $S$-global minimal equation over $K$.
  \end{enumerate}
\end{theorem}

\begin{proof}
  The equivalence between (1) and (2) follows from $\mu(\Delta_{\phi/K})=\overline\fa_{\phi/K}$.
  
  (3)$\Rightarrow$(2). Let $\psi_T=\iota(T)+g_1\tau+\cdots+g_r\tau^r$ be an $S$-global minimal equation for $\phi$ over $K$. Then for each $P\in \mathcal{S}_K-S$, we may take $\Delta(\phi/K)_P=g_r$, hence $\mu(\Delta(\phi/K))$ is the trivial $S$-divisor class.
  
  (2)$\Rightarrow$(3). Let $\phi_T=\iota(T)+g_1\tau+\cdots+g_r\tau^r$. For each $P\in \mathcal{S}_K-S$, there exists $u_P\in K_P^\times$ such that $u_P\phi_T u_P^{-1}$ is minimal for $\phi$ at $P$. Then 
  $$\fa_{\phi/K}=-\sum_{P\in \mathcal{S}_K-S}v_P(u_P)P.$$
  Assume that $\fa_{\phi/K}=(u)_S$ for some $u\in K^\times$. Then $v_P(u_P)=-v_P(u)$ for all $P\in \mathcal{S}_K-S$. Let $\psi=u^{-1}\phi u$. It is easy to check that
  $$\psi_T=\iota(T)+u^{q-1}g_1\tau+\cdots+u^{q^r-1}g_r\tau^r$$
  is a minimal equation for $\phi$ at any $P\in \mathcal{S}_K-S$, i.e. it is an $S$-global minimal equation.
\end{proof}

\begin{remark}
	\label{reex}
	The phenomenon in Proposition \ref{qr21} is special to \(q = 2\). For example, let
	$q = 3$, and $E:y^{2} = x^{3} - x$ be an elliptic curve with function field $K = \mathbb{F}_{3}(x,y)$. Let the \(A\)-structure be given by \(T\mapsto x\), and let \(S\) consist of the unique point at infinity. The curve has four \(\mathbb{F}_{3}\)-points $\infty ,\  (0,0),\  (1,0),\  (2,0),$ and
	\[
	\mathrm{Cl}_S(K)\simeq E(\mathbb{F}_3)\simeq (\mathbb{Z} / 2\mathbb{Z})^2.
	\]
	If \(P = (0,0)\), then $\operatorname {div}(x) = 2P - 2\infty .$ For the rank one Drinfeld module $\phi_{T} = x + x\tau $, the local minimalization exponent at \(P\) is 1, while it is 0 at every other finite place. Hence
	\[
	\overline{\mathfrak{a}}_{\phi /K} = [P]\neq 0,
	\]
	and $\phi$ has no $S$-global minimal equation.
\end{remark}

\begin{corollary}
  If the $S$-class number of $K$ is $1$, then any Drinfeld module over $K$ has an $S$-global minimal equation over $K$.
\end{corollary}

\begin{corollary}[Setzer-type result]
  Let $r$ be a positive integer. If the $S$-class number of $K$ is prime to $q^r-1$, then any rank $r$ Drinfeld module over $K$ with good reduction outside $S$ has an $S$-global minimal equation.
\end{corollary}

\begin{proof}
	Let $\phi / K$ be a rank $r$ Drinfeld module. The fact that $\phi$ has good reduction outside $S$ implies that every leading coefficient of a local minimal equation is a unit. Hence we have $\mathcal D_{\phi/K} = 0$. Taking divisor classes in equation \eqref{disc} gives 
	\[
	(q^r-1)\overline\fa_{\phi/K} = 0.
	\]
	Since the $S$-class number of $K$ is prime to $q^r-1$, the class $\overline\fa_{\phi/K}$ is trivial. Theorem \ref{discthm} now applies.
\end{proof}

\begin{theorem}
  Assume that $(q,r) \neq (2,1)$. Let $\mathfrak C$ be an $S$-divisor class of $K$. There exists a rank $r$ Drinfeld module $\phi$ over $K$ with $S$-Drinfeld class $\overline \fa_{\phi/K}=\mathfrak C$.
\end{theorem}
\begin{proof}
  By the Tchebotarev Density Theorem (cf. \cite[Theorem~9.13]{Rosen}), there exist infinitely many prime divisors $P$ in $\mathfrak C$. Let $P_0$, $P_1$, ..., $P_r$ be distinct prime ideals in $\mathfrak C$ and $v_0$, $v_1$, ..., $v_r$ be the associated normalized valuations. The fractional ideals $P_0P_i^{-1}$ ($1\le i\le r$) are principal. Let $a_i\in K^\times$ be such that 
  $$P_0P_i^{-1}=(a_i),\ \ \ 1\le i\le r.$$
  Set $g_i=a_i^{-1}$ for $1\le i\le r$ and consider the rank $r$ Drinfeld module $\phi$ over $K$ with 
  $$\phi_T=\iota(T)+g_1\tau+\cdots+g_r\tau^r.$$
  We claim that $\phi$ is a rank $r$ Drinfeld module over $K$ with $S$-Drinfeld class $\overline \fa_{\phi/K}=\mathfrak C$.
  
  Indeed, for $P\not\in S\cup\{P_0,P_1,...,P_r\}$, $v_P(g_i)=0$ for $1\le i\le r$ and $\phi_T$ is minimal for $\phi/K$ at $P$.
  
  For $P=P_i$ and $i\ne 0$, we have
  $$v_P(g_i)=v_i(g_i)=v_i(a_i^{-1})=1,\ \ \ v_P(g_j)=0 \text{ for }j\ne i.$$
  Hence $\phi_T$ is minimal at $P\in \{P_1,\ ...,\ P_r\}$.
  
  For $P=P_0$, let $\psi=\pi_{P_0}^{-1}\phi\pi_{P_0}$. Then $\psi_T=\iota(T)+\pi_{P_0}^{q-1}g_1\tau+\cdots+\pi_{P_0}^{q^r-1}g_r\tau^r$.  Since
  $$v_0(\pi_{P_0}^{q^i-1}g_i)=q^i-1+v_0(g_i)=q^i-2 \text{ for } 1\le i\le r,$$
  $\psi_T$ is minimal at $P_0$ for $\phi/K$. Note that we have excluded the case $(q,r)=(2,1)$, thus $q^r-2>0$.
  
  It is then easy to check that $\overline \fa_{\phi/K}=[P_0] =\mathfrak C$ and the theorem follows.
\end{proof}

\begin{corollary}
Let $r$ be a positive integer and $(q,r) \neq (2,1)$. If the $S$-class number of $K$ is greater than $1$, then there exists a rank $r$ Drinfeld module over $K$ which does not have an $S$-global minimal equation over $K$.
\end{corollary}

\section{Counting Drinfeld modules}\label{sec:density} 
In this section, we use the notation from Section \ref{sec:global} and fix the following setting:
\begin{itemize}
  \item For each place $P \in \mathcal{S}_K $ we normalize the absolute value by $| a |_P = Q^{-d_P v_P(a)}$.
  \item For $g_1$, $g_2$, ..., $g_r\in \mathcal O_{K,S}$, define the height function by
    \begin{equation*}
      H([g_1,\ ...,\ g_r,\ 1])=\prod_{P\in \mathcal{S}_K}\max\{|g_1|_P,\ ...,\ |g_r|_P,\ 1\}.
    \end{equation*}
  \item For two functions $f(x)$ and $g(x)$ with $g(x) \ge 0$, we write $f(x) = O(g(x))$ if there exists a constant $c \in \mathbb{R}_+$ such that $|f(x)|\le cg(x)$.
\end{itemize}
For a given $S$-divisor class of $K$, we compute the asymptotic equation density of rank $r$ Drinfeld modules over $K$ whose Drinfeld $S$-class is the given class. Let $\mathfrak C$ be an $S$-divisor class of $K$ and let $N_r(\mathfrak C,t)$ be the number of tuples $(g_1,\ ...,\ g_r)\in\mathcal O_{K,S}^r$ such that $g_r\ne 0$, $H([g_1,\ ...,\ g_r,\ 1])\le t$, and the rank $r$ Drinfeld module $\phi$ over $K$ determined by $\phi_T=\iota(T)+g_1\tau+\cdots+g_r\tau^r$ has $S$-Drinfeld class equal to $\mathfrak C$. Let $D_r(t)=\sum_{\mathfrak C}N_r(\mathfrak C,t)$. We prove the following result in this section.

\begin{theorem}	\label{cthm}
    Let $K$ be a finite separable extension of
    $\mathbb F_q(T)$,  $S$ be a finite set of places of $K$ containing all places above $\infty$, and fix an integer $r\ge 1$. Let $B_r = q\frac{1-q^r}{1-q}-r$. For $(q,r) \neq (2,1)$ and a given divisor class $\mathfrak{C} \in \Cl_S(K)$, the asymptotic equation density of $\mathfrak{C}$ is
  \begin{equation*}
    \rho_r^{\mathrm{eq}}(\mathfrak C)= \lim_{t\ra \infty}\frac{N_r(\mathfrak C,t)}{D_r(t)}=\frac{\zeta_{K,S}(\mathfrak{C}^{-1},B_r)}{\zeta_{K,S}(B_r)}.
  \end{equation*}
\end{theorem}

\subsection{Counting height shells.}
We count $r$-tuples with given height. Let $X/F_K $ be the smooth projective curve with function field $K$. Consider the diagonal embedding 
\begin{align*}
	\mathcal O_{K,S}  & \hookrightarrow K_S :=\prod_{P\in S} K_P.\\
	g_i & \mapsto (g_{i,P})_{P \in S} 
\end{align*}
For $\textbf{g}= (g_1, \cdots , g_r) \in K^r$, define
\[
m_P(\textbf{g}) = \max \{0, -v_P(g_1), \cdots , -v_P(g_r) \}.
\] 
The height of $\textbf{g} \in \mathcal O_{K,S}^r$ will be 
\[
H([g_1,\cdots,g_r,1]) = \prod_{P\in S} Q^{d_P m_P(\textbf{g})}.
\]
We consider regions in $K_S^r$. Define $$\widetilde{R}_{r,D} := \{\textbf{g} \in \mathcal O_{K,S}^r : H([g_1,\cdots,g_r,1]) = Q^D \}$$ and $R_{r,D} := \{\textbf{g} \in \widetilde{R}_{r,D} : g_r \neq 0 \}$. Take $\delta = \gcd\{d_P: P\in S \}$. It is easy to see that if $\delta \nmid D$, then $R_{r,D} = \emptyset$. For the rest of this section, we always assume that $\delta \mid D$.

For each $P\in S$, choose a Haar measure $\mu_P$ on $K_P$ such that $\mu_P(\mathcal O_{K,P}) =1$, and let $\mu$ be the product measure of $\mu_P$ on $K_S$ and $\mu^{\otimes r}$ on $K_S^r$. We calculate the covolume of $\mathcal O_{K,S}$ in $K_S$. 

\begin{lemma}
	With notation as above, the diagonal lattice $\mathcal{O}_{K,S}$ has covolume $\Cov (\mathcal O_{K,S}) = Q ^{g-1}$, where $g$ is the genus of $X$. 
\end{lemma}
\begin{proof}
	Let $E = \sum_{P\in S} m_P P $ be an effective $S$-supported divisor, with $\deg E > 2g-2$. Let $B(E) := \prod_{P\in S} \pi_P^{-m_P} \mathcal O_P \subset K_S$ be the associated open compact box, we have $\vol (B(E)) = \prod_{P\in S} Q^{m_P d_P} = Q^{\deg E}$.
	
	We claim that $K_S = \mathcal O_{K,S} + B(E)$. Indeed, for any $x = (x_P)_{P\in S} \in K_S$, we can find another effective $S$-supported divisor $E' \ge E$ such that $x \in B(E')$. Let $\mathcal O_X(E)$ denote the invertible sheaf associated to $E$ and $H^0(X,\mathcal O_X(E)) = L(E) = \{f\in K^{\times} : \Div(f) +E \ge 0 \} \cup \{0 \}$, with $F_K$-dimension $l(E)$. By the Riemann-Roch Theorem we have $H^1(X,\mathcal O_X(E)) = 0 $ and $l(E) = \deg E +1-g$. Taking cohomology of the exact sequence 
	\[
	0 \to \mathcal O_X(E) \to \mathcal O_X(E') \to \mathcal O_X(E')/\mathcal O_X(E) \to 0,
	\]
	we obtain a surjection 
	\[
	L(E') \twoheadrightarrow H^0(X,\mathcal O_X(E')/\mathcal O_X(E)) \cong B(E')/B(E),
	\]
	which means that there exists $f\in L(E') \subset \mathcal O_{K,S}$ such that $x-f \in B(E)$, the claim follows. 
	
	Therefore $\mathcal O_{K,S}$ is cocompact in $K_S$, and its covolume is
	\begin{align*}
		\Cov (\mathcal O_{K,S})& = \frac{\vol (B(E))}{\# (B(E) \cap \mathcal O_{K,S})} = \frac{\vol (B(E))}{\# L(E)}\\
		& = \frac{Q^{\deg E}}{Q^{\deg E +1-g}} = Q^{g-1}.
	\end{align*}
The lemma follows.
\end{proof}

For $\textbf{x}_P= (x_1, \cdots , x_r) \in K_P^r$, define $m_P(\textbf{x}_P) = \max \{0, -v_P(x_1), \cdots , -v_P(x_r) \}$. The volume of the local shell $\{\textbf{x}_P \in K_P^r : m_P(\textbf{x}_P) = m \}$ is 
\begin{equation*}
	\omega_P(m) = \begin{cases}
	1, & m=0, \\
	Q^{d_P rm} -Q^{d_P r(m-1)} , & m\ge 1.
	\end{cases}
\end{equation*}

For $D\in \mathbb{Z}_{\ge 0}$, 
define 
 \[
   W_{r,D} := \vol\{\textbf{x} \in K^r_S: \prod_{P\in S} \max \{1, |x_{1,P}|_P, \cdots, |x_{r,P}|_P\} =Q^D \},  
 \]
  where $x_{i,P}$ is the $P$-component of the $i$-th coordinate of $\textbf{x}$. Then 
\[
W_{r,D} = \sum_{\substack{m_P \ge 0 \\ \sum_{P\in S} d_P m_P = D}} \prod_{P\in S} \omega_P(m_P). 
\] 
Its generating function is 
\begin{align*}
	F(z) = \sum_{D\ge0} W_{r,D} z^D & = \prod_{P\in S} \sum_{m \ge 0} \omega_P(m) z^{d_P m} \\
	& = \prod_{P\in S} (1+\sum_{m \ge 1} (Q^{d_P rm} -Q^{d_P r(m-1)})z^{d_P m}) \\
	&= \prod_{P\in S} \frac{1-z^{d_P}}{1-Q^{rd_P} z^{d_P}}.
\end{align*}
Furthermore, the following proposition counts the number of points in $\widetilde{R}_{r,D}$. 
\begin{proposition}
	\label{cptR}
	For $D$ large enough, 
	\[
	\# \widetilde{R}_{r,D} = Q^{r(1-g)}W_{r,D}.
	\]
	If $s=| S |\ge 2$, then 
	\begin{align}
		W_{r,D} = \delta \frac{Q^{rD} D^{s-1}}{(s-1)!} \prod_{P\in S} \frac{1-Q^{-r d_P}}{d_P} + O(Q^{rD} D^{s-2}).
	\end{align}
	If $s=|S|=1$, then
    \[
    W_{r,D} = \delta Q^{rD} \frac{1-Q^{-r d_{\infty}}}{d_{\infty}} + O(1).
    \]
\end{proposition}
\begin{proof}
	For $\textbf{g} \in \mathcal O_{K,S}^r$, define $\mathcal{D}(\textbf{g}) = \sum_{P\in S} \max \{0, -v_P(g_1), \cdots, -v_P(g_r) \}P $. Suppose $E = \sum_{P\in S} m_P P $ is an effective $S$-supported divisor. First we count $\textbf{g}$ with $\mathcal{D}(\textbf{g}) = E$. Let $S_+(E) = \{P\in S : m_P>0\}$. The number of $\textbf{g}$ with $\mathcal{D}(\textbf{g}) \le E$ when $\deg E > 2g-2$ is exactly $\#L(E)^r = Q^{rl(E)}$. By the inclusion-exclusion principle we have that if for any $T\subset S_+(E)$, $E_T = E-\sum_{P\in T} P  $ satisfies $\deg E_T > 2g-2$, then 
	\begin{align*}
		\# \{\textbf{g} \in \mathcal O_{K,S}^r :\mathcal{D}(\textbf{g}) = E \} & = \sum_{T\subset S_+(E)} (-1)^{|T|}Q^{rl(E_T)} \\
		& = Q^{r(\deg E+1-g)} \sum_{T\subset S_+(E)} (-1)^{|T|}Q^{-r\deg T} \\
		& = Q^{r(1-g)} Q^{r \deg E} \prod_{P\in S_+(E)} (1-Q^{-r d_P}) \\
		& = Q^{r(1-g)} \prod_{P\in S} \omega_P (m_P).
	\end{align*} 
	which is exactly the ratio of the volume of the local shell to $\Cov (\mathcal O_{K,S}^r)$. Thus we get 
	\[
	\# \widetilde{R}_{r,D} =\sum_{\deg E = D}\# \{\textbf{g} \in \mathcal O_{K,S}^r :\mathcal{D}(\textbf{g}) = E \} =Q^{r(1-g)}W_{r,D}.
	\]
	
  The asymptotic estimate for $W_{r,D}$ follows from the standard coefficient extraction for rational generating functions (cf. \cite[Theorem IV.9]{Flajolet}). We check the case $\delta = 1$. In this case $z = Q^{-r}$ is the only pole of order $s$ of the generating function and all the poles lie on the circle $|z|=Q^{-r}$. Thus $z = Q^{-r}$ gives the leading asymptotic term. Near $z=Q^{-r}$, 
  \[
  1-Q^{rd_P} z^{d_P} = d_P (1-\frac{z}{Q^{-r}}) + O((1-\frac{z}{Q^{-r}})^2).
  \]
  Hence we have $$F(z) \sim \prod_{P\in S} \frac{1-Q^{-r d_P}}{d_P} (1-\frac{z}{Q^{-r}})^{-s}.$$
 Note that $ \binom{D+s-1}{s-1} = \frac{D^{s-1}}{(s-1)!} +O(D^{s-2})$, whence the asymptotic form follows.
\end{proof}

Recall that we always assume that $\delta | D$. 
\begin{lemma}\label{lemrrd}
	For $D = k \delta$ large enough with $ k \in \mathbb{Z}$, we have 
	\[
	\# (\widetilde{R}_{r,D} \backslash R_{r,D}) = O(Q^{(r-1) D} D^{s-1}),
	\] 
	hence 
	\[
	\lim_{D \to \infty} \frac{\# R_{r,D}}{\# \widetilde{R}_{r,D}} = 1.
	\]
\end{lemma}

\begin{proof}
	For $r\geq 2$ , the condition $g_{r} = 0$ leaves an $(r - 1)$-tuple with the same height condition, the estimate in Proposition \ref{cptR} gives the lemma. For $r = 1$ the rank-deficient set consists only of the zero tuple, which does not occur in a positive height shell.
\end{proof}

\subsection{Congruence conditions.}
 Given $r$ ideals $I_1,\cdots, I_r$, for $a_1,\cdots,a_r \in \mathcal O_{K,S}$, define
\[
R_{r,D}(a_1,\cdots,a_r): = \{\textbf{g} \in \widetilde{R}_{r,D} :g_i \equiv a_i\mod I_i, 1 \le i \le r \}.
\]
Let $E_i$ denote the associated effective divisor of $I_i$. We count the number of points in $R_{r,D}(a_1,\cdots,a_r)$.

\begin{proposition}
	\label{countprop}
	For $D\ge D_0 = 2g-1+\sum_{v\in S} d_v+ \max \{\deg E_i : 1 \le i \le r\}$, $\# R_{r,D}(a_1,\cdots,a_r) = \# \widetilde{R}_{r,D} / \prod_{i=1}^{r} N_S(I_i)$.
\end{proposition}
\begin{proof}
	 In the inclusion-exclusion formula in the proof of Proposition \ref{cptR}, the summands are the spaces $L(E_{T})$. For \(D\) sufficiently large, uniformly for every \(E\) and \(T\) occurring there, $\deg (E_{T} - E_{i}) > 2g - 2.$ The exact sequence
	 \[
	 0\to \mathcal{O}_{X}(E_{T} - E_{i})\to \mathcal{O}_{X}(E_{T})\to \mathcal{O}_{X}(E_{T})|_{E_{i}}\to 0
	 \]
	 therefore gives a surjective reduction map
	 \[
	 L(E_{T})\twoheadrightarrow \mathcal{O}_{K,S} / I_{i}.
	 \]
	 Every fiber has cardinality
	 \[
	 Q^{l (E_{T} - E_{i})} = Q^{l (E_{T}) - \deg E_{i}} = \frac{Q^{l(E_{T})}}{N_{S}(I_{i})}.
	 \]
	 Thus every inclusion-exclusion summand is multiplied by the same factor $ \prod_{i = 1}^{r}N_{S}(I_{i})^{-1}$. The result follows.
\end{proof}

In the next proposition we count $r$-tuples with prescribed local
minimalization exponents. For a place $P\in \mathcal{S}_K -S $, we write
$C_b^P$, $c_b^P$, $\pi_b^P$ and $f_P$ for the local objects $C_b$, $c_b$, $\pi_b$ and $f$
from Section~\ref{sec:local}. For $\textbf{g}\in R_{r,D}$, $f_P(\textbf{g})=0$ for almost all $P\in \mathcal{S}_K -S $. Hence
\begin{equation}\label{eq:I-of-g}
 I(\textbf{g}):=\prod_{P\in \mathcal{S}_K -S }P^{f_P(\textbf{g})}
\end{equation}
is a well-defined $S$-integral ideal. The associated divisor of $I(\textbf{g})$ is the negative of the $S$-Drinfeld
divisor of the Drinfeld module determined by $\textbf{g}$.

We first record a uniform estimate which will be used both for the infinite
sieve and for the later summation over $S$-integral ideals.

\begin{lemma}\label{lem:ideal-tail}
There are constants $C>0$ and $D_1$, depending only on $K,S,r$, such that for
every $S$-integral ideal $J$ and every $D=k\delta \ge D_1$,
$$\#\{ \mathbf{g} \in R_{r,D}: J\mid I(\mathbf{g})\}
 \le C\,|R_{r,D}|\,N_S(J)^{-B_r}.$$
Consequently, for $D=k\delta$, 
\begin{equation}\label{eq:prime-tail}
 \lim_{Z\to\infty}\ \limsup_{D\to\infty}
 \frac{\#\{\mathbf{g}\in R_{r,D}:
 f_P(\mathbf{g})\ge 1\text{ for some } P\in \mathcal{S}_K -S ,
 d_P>Z\}}{|R_{r,D}|}
 =0.
\end{equation}
\end{lemma}

\begin{proof}
Let $E_J$ be the effective divisor associated to $J$ and write
$a=\deg E_J$. Let $E=\mathcal{D}(\textbf{g})$ be the effective $S$-supported divisor as in the proof of
Proposition~\ref{cptR}. If $J\mid I(\textbf{g})$, then
\[
 g_i\in L\bigl(E-(q^i-1)E_J\bigr),\qquad 1\le i\le r.
\]
Since $g_r\ne0$, this set can be nonempty only if
$(q^r-1)a\le D$. Hence every divisor
$E-(q^i-1)E_J$ occurring above has nonnegative degree, and the elementary
bound $l (B)\le \deg B+1$ gives
\[
 \prod_{i=1}^r
 Q^{l(E-(q^i-1)E_J)}
 \le
 Q^{r(D+1)-B_ra}.
\]
The number of effective $S$-supported divisors of degree $D$ is
$O((D+1)^{s-1})$. Thus Proposition~\ref{cptR} and Lemma \ref{lemrrd} give
\[
 \#\{\textbf{g}\in R_{r,D}:J\mid I(\textbf{g})\}
 \le C Q^{r(D+1)-B_ra} (D+1)^{s-1}
 \le C' |R_{r,D}|N_S(J)^{-B_r},
\]
where $C,C'>0$, depending only on $K,S,r$, uniformly in $J$ and $D$.

Taking $J=P\in \mathcal{S}_K -S $ and using the union bound, we have 
\[
\frac{\#\{\textbf{g}\in R_{r,D}:f_P(\textbf{g})\ge1\text{ for some }P\in \mathcal{S}_K -S ,d_P>Z\}}{|R_{r,D}|}  \le C\sum_{\substack{P\in \mathcal{S}_K -S \\ d_P>Z}}N_P^{-B_r}.
\]
Note that $(q,r)\ne(2,1)$, so $B_r>1$. The series $\sum_{P\in \mathcal{S}_K -S }N_P^{-B_r}$ converges and its tail tends
to zero, proving equation \eqref{eq:prime-tail}.
\end{proof}

\begin{proposition}
	\label{GID}
	For any $S$-integral ideal $I\subset \mathcal O_{K,S}$, let $E = \sum_{P\in \mathcal{S}_K -S } v_P(I)P $ be the associated effective divisor. Let $m_P= v_P(I) $, $T = \{P : m_P > 0\}$ and let 
	\[
	G_r(I,D) := \# \{\mathbf{g} \in R_{r,D} : \pi_{m_P}^P(\mathbf{g})\in C_{m_P}^P\  \text{for all}\  P\in \mathcal{S}_K -S   \}.
	\]
	Let $\alpha(I) =  Q^{-B_r\deg I }$. Then for $D = k \delta$ with $k \in \mathbb{Z}$,  
	\begin{equation}\label{limGID}
		\lim_{D \to \infty} \frac{G_r(I,D)}{\# R_{r,D}} =  \zeta_{K,S}(B_r)^{-1} \alpha(I) .
	\end{equation}
\end{proposition}

\begin{proof}
Fix $Z\ge1$ and let $\mathcal P_Z:=\{P\in \mathcal{S}_K -(S \cup T):d_P\le Z\}.$ This is a finite set. Let $G_{r,Z}(I,D)$ be the number of $\textbf{g}\in R_{r,D}$ such that
\[
 f_P(\textbf{g})=m_P\quad(P\in T),
 \qquad
 f_P(\textbf{g})=0\quad(P\in\mathcal P_Z).
\]
For a subset $T' \subset\mathcal P_Z$, let $F_r(T',I,D)$ be the number of tuples in
$R_{r,D}$ satisfying
\[
 f_P(\textbf{g})=m_P\quad(P\in T),
 \qquad
 f_P(\textbf{g})\ge1\quad(P\in T').
\]
Then finite inclusion-exclusion gives
\begin{equation}\label{eq:finite-sieve}
 G_{r,Z}(I,D)
 =\sum_{T'\subset\mathcal P_Z}(-1)^{\#T'}F_r(T',I,D).
\end{equation}

For $P\in T$, Proposition~\ref{funcf} says that the condition
$f_P(\textbf{g})=m_P$ is represented by the
$c_{m_P}^P=N_P^{B_r}-1$ residue classes in $C_{m_P}^P$,
modulo $P^{(m_P+1)(q^i-1)}$ in the $i$-th coordinate. For $P\in T'$,
the condition $f_P(\textbf{g})\ge1$ is the single residue condition $g_i\equiv0\pmod{P^{q^i-1}},$ $1\le i\le r.$
For fixed $T\cup T'$, the Chinese remainder theorem, Lemma \ref{lemrrd} and Proposition~\ref{countprop} apply for all sufficiently large $D$. 
Therefore
\begin{equation*}\label{eq:F-limit}
 \lim_{D\to\infty}
 \frac{F_r(T',I,D)}{\#R_{r,D}}
 =
 \prod_{P\in T}
 \frac{N_P^{B_r}-1}{N_P^{(m_P+1)B_r}}
 \prod_{P\in T'}N_P^{-B_r}.
\end{equation*}
Taking the limit in the finite sum in equation \eqref{eq:finite-sieve} yields
\begin{equation*}\label{eq:truncated-product}
 \lim_{D\to\infty}
 \frac{G_{r,Z}(I,D)}{\#R_{r,D}}
 =
 \prod_{P\in T}
 \frac{N_P^{B_r}-1}{N_P^{(m_P+1)B_r}}
 \prod_{P\in\mathcal P_Z}(1-N_P^{-B_r}).
\end{equation*}

It remains to remove the cutoff $Z$. If an $r$-tuple is counted by
$G_{r,Z}(I,D)$ but not by $G_r(I,D)$, then
$f_P(\textbf{g})\ge1$ for some $P\in \mathcal{S}_K -(S\cup T)$ with $d_P>Z$. Hence
Lemma~\ref{lem:ideal-tail} gives
\begin{equation*}\label{eq:G-tail}
 0\le
 \frac{G_{r,Z}(I,D)-G_r(I,D)}{\#R_{r,D}}
 \le
 C\sum_{\substack{P\in \mathcal{S}_K -(S\cup T)\\ d_P>Z}}N_P^{-B_r}.
\end{equation*}
The right-hand side is independent of $D$ and tends to zero as
$Z\to\infty$. Thus we obtain
\begin{align*}
 \lim_{D\to\infty}\frac{G_r(I,D)}{\#R_{r,D}}
 & =
 \prod_{P\in T}
 \frac{N_P^{B_r}-1}{N_P^{(m_P+1)B_r}}
 \prod_{P\in \mathcal{S}_K -(S\cup T)}(1-N_P^{-B_r})\\
 & =
 \prod_{P\in T}N_P^{-m_PB_r}
 \prod_{P\in \mathcal{S}_K -S}(1-N_P^{-B_r})\\
 & =
 \zeta_{K,S}(B_r)^{-1}N_S(I)^{-B_r}.
\end{align*}
The proposition follows.
\end{proof}

\subsection{Proof of Theorem \ref{cthm}} We can rewrite $G_r(I,D)$ from Proposition \ref{GID} as 
\[
G_r(I,D) = \# \{\textbf{g} \in R_{r,D} : I(\textbf{g}) = I \}.
\]
For a shell with height $D=k\delta$, define $n_r(\mathfrak C,D)
 :=\#\{\textbf{g}\in R_{r,D}:[I(\textbf{g})]=\mathfrak C^{-1}\}$ and $d_r(D):=\#R_{r,D}$.
	By this definition we find that
	\[
	n_r(\mathfrak C,D) = \sum_{I\in \mathfrak C^{-1}} G_r(I,D).
	\]
Then from Lemma~\ref{lem:ideal-tail}
and Proposition~\ref{GID}, we have
\begin{equation*}\label{eq:shell-class-limit}
 \lim_{D\to\infty}\frac{n_r(\mathfrak C,D)}{d_r(D)}
 =
 \frac{1}{\zeta_{K,S}(B_r)}
 \sum_{\substack{I\ S\text{-integral }\text{ideal}\\{}[I]=\mathfrak C^{-1}}}
 N_S(I)^{-B_r}
 =
 \frac{\zeta_{K,S}(\mathfrak C^{-1},B_r)}{\zeta_{K,S}(B_r)}.
\end{equation*}

It remains to pass from shell counts to the cumulative height counts in
the statement of the theorem. Taking the sum over $D$ we obtain
\[
 \lim_{t\to\infty}\frac{N_r(\mathfrak C,t)}{D_r(t)}
 =\frac{\zeta_{K,S}(\mathfrak C^{-1},B_r)}{\zeta_{K,S}(B_r)},
\]
as the denominator tends to infinity
by Proposition~\ref{cptR}. This proves Theorem \ref{cthm}.

\begin{remark}\label{remark:notuni}
	The class distribution is in general not uniform. Consider the field in Remark \ref{reex}. Its affine zeta function is
	\[
	\zeta_{K,S}(u) = \frac{1 + 3u^2}{1 - 3u},\qquad u = 3^{-s}.
	\]
	Here $h_{K,S} = 4$. For the rank 2 case, $B_{2} = (3 - 1) + (9 - 1) = 10.$ Since the trivial partial zeta function contains the unit ideal,
	\[
	\frac{\zeta_{K,S}(\mathfrak{C}_0,10)}{\zeta_{K,S}(10)}\geq \frac{1}{\zeta_{K,S}(10)} >0.9999.
	\]
    
    Now let $k=\mathbb{F}_3(x)$. Choose distinct positive integers $d_1<\cdots<d_m,\  3\nmid d_i,$ and set Artin-Schreier extensions
\[
  K_m=\mathbb{F}_3(x,y_1,\ldots,y_m),
  \qquad
  y_i^3-y_i=x^{d_i}(x^3-x).
\]
Hence the Artin-Schreier classes are linearly independent and $[K_m:k]=3^m.$ We refer to \cite[Proposition 3.7.8]{Stichtenoth}  for more information on Artin-Schreier extensions, including ramification, different exponents, and genus formulas.

One finds that infinity is totally ramified and there is a unique degree-one place \(P_\infty\) above it. Each of the places
\(x=0,1,2\) splits completely in \(K_m\).  Consequently \(K_m\)
has at least ${3^{m+1}}$ finite degree-one places. Set \(S=\{P_\infty\}\), \(P_\infty\) has degree one. For rank \(r=1\), $B_1=3-1=2$. Let \(\mathfrak{C}_0\) denote the trivial \(S\)-class, and define
\[
  a_n
  =
  \#\{D\ge0:
  \operatorname{supp}(D)\cap S=\emptyset,\,
  \deg D=n,\,[D]=\mathfrak{C}_0\}.
\]
Since \(S\) consists of one degree-one place, using \(l((n-1)P_\infty)\le n\) we obtain
\[
  a_n
  =
  \frac{
    3^{l(nP_\infty)}
    -
    3^{l((n-1)P_\infty)}
  }{2} \le3^{n+1}.
\]
Hence $\zeta_{K_m,S}(\mathfrak{C}_0,2)\le \sum_{n\ge0}3^{-n+1}<5,$
while the \(3^{m+1}\) finite degree-one places give $\zeta_{K_m,S}(2)\ge(1-3^{-2})^{-3^{m+1}}$. The density $\zeta_{K_m,S}(\mathfrak{C}_0,2)/\zeta_{K_m,S}(2)$ can be arbitrarily small as $m \to \infty$.
\end{remark}

\section{Counting isomorphism classes}\label{sec:iso}
In this section, we count isomorphism classes of Drinfeld modules using the weighted-projective counting theorem \cite[Theorem~4.1.1]{Phillips}. For the convenience of readers, we adopt the notation of \cite{Phillips}. First we recall the  definition of the weighted projective stack (cf. \cite[Definition 2.2.1]{Phillips}).
\begin{definition}
    Let $\mathbb{A}^r$ denote the affine $r$-space, and let $\mathbb{G}_m$ denote the multiplicative group scheme. Given $\mathbf w_r=(q-1,\dots,q^r-1)$, the \emph{weighted projective stack} $\mathcal P(\mathbf w_r)$ is defined to be the quotient stack 
    \[
    \mathcal P(\mathbf w_r) :=[(\mathbb{A}^r-\{0\})/ \mathbb{G}_m]
    \]
    with respect to the action
    \begin{align*}
        \mathbb{G}_m \times (\mathbb{A}^r-\{0\}) &\to (\mathbb{A}^r-\{0\}) \\
        (\lambda , (x_0,\dots,x_{r-1})) &\mapsto (\lambda^{q-1}x_0,\dots,\lambda^{q^r-1}x_{r-1}).
    \end{align*}
\end{definition}

Choose one finite place $P_0 \in \mathcal{S}_K -S $. At \(P_0\) impose the projective local condition
\begin{equation*}
    \Omega_{P_0}
    :=
    \left\{
       [x_1:\cdots:x_r]\in
       \mathcal P(\mathbf w_r)(K_{P_0})
       :x_r\ne0
    \right\},
    \label{eq:Omega-v0}
\end{equation*}
where $\mathbf w_r = (q-1,\dots,q^r-1)$. For every other finite place there is no restriction.  The affine cone
of \(\Omega_{P_0}\), intersected with the integral vectors occurring in the local factor, is
\[
   \Omega_{P_0}^{\mathrm{aff}}\cap\mathcal O_{K,P_0}^r
   =
   \left\{
      (x_1,\ldots,x_r)\in\mathcal O_{K,P_0}^r:x_r\ne0
   \right\}.
\]
Its complement in \(\mathcal O_{K,P_0}^r\) is $\mathcal O_{K,P_0}^{r-1}\times\{0\}$, which has product measure \(0\). Consequently, $\Omega_{P_0}^{\mathrm{aff}}\cap\mathcal O_{K,P_0}^{r}$ has measure 1. In terms of the notation in \cite{Phillips}, $m_{P_0}(\Omega_{P_0}^{\mathrm{aff}}\cap\mathcal O_{K,P_0}^{r})=1.$

The boundary of the above affine condition is contained in the
hyperplane \(x_r=0\), hence it also has measure \(0\), as required in
\cite[Theorem~4.1.1]{Phillips}. Notice that for a \(K\)-rational point the
condition \(x_r\ne0\) at this one completion is equivalent to
\(g_r\ne0\) in \(K\); thus this local condition cuts out exactly the rank
 \(r\) locus.

At \(P_\infty\) we impose no projective restriction, i.e. $\Omega_\infty=\mathcal P(\mathbf w_r)(K_\infty)$.
For this trivial condition, the compact affine set is its height-zero fundamental slice
\[
    \mathcal F_\infty(0):=\left\{x=(x_1,\ldots,x_r)\in K_\infty^r-\{0\}:\operatorname{ht}_{\mathbf w_r,\infty}(x)=0\right\},
\]
where
\[
    \operatorname{ht}_{\mathbf w_r,\infty}(x)=-d_\infty\min_{1\le i\le r}\left\lfloor\frac{v_\infty(x_i)}{w_i}\right\rfloor.
\]
Write $h_K:=\#\operatorname{Pic}^0(X)$ and use the full zeta function $\zeta_K(s):=\prod_{P\in \mathcal{S}_K}(1-Q^{-d_P s})^{-1}$.
With \(\Sigma=\{P_0\}\), \cite[Theorem~4.1.1]{Phillips} gives
\begin{align*}
 \kappa_r&=\frac{h_K\gcd(Q-1,w_1,\ldots,w_r)}{\zeta_K(B_r)\,Q^{r(g-1)}(Q-1)}
 \left(\frac{m_\infty(\{x\in\Omega_\infty^{\mathrm{aff}}:\operatorname{ht}_{\mathbf w_r,\infty}(x)=0\})}{m_\infty(\{x\in K_\infty^r:\operatorname{ht}_{\mathbf w_r,\infty}(x)=0\})}\right) 
 \prod_{P\in\Sigma}m_P(\Omega_P^{\mathrm{aff}}\cap\mathcal O_{K,P}^{r})\notag\\
 &=\frac{h_K(q-1)}{\zeta_K(B_r)\,Q^{r(g-1)}(Q-1)}.
 \label{eq:kappa-before-gcd}
\end{align*}
In particular, for \(r\ge2\), the number of isomorphism classes of rank $r$ Drinfeld modules with weighted height $b$ (cf. Section \ref{subsubsec:isodensity}) is
\begin{equation}
 N_r^{\mathrm{iso}}(b) = \kappa_r Q^{B_r b}+
 \begin{cases}
   O(Q^b b),& r=2\ \text{and}\ d_\infty=1,\\[2mm]
   O\!\left(Q^{\,b(B_r-(q-1)/d_\infty)}\right),& \text{otherwise}.
 \end{cases}
 \label{eq:total-isomorphism-count}
\end{equation}

For the $S$-Drinfeld class condition, we use the
divisor-class decomposition 
\[
M(D,b) := \# \{x \in \mathcal P(\mathbf w_r)(K) :  \operatorname{ht}_{\mathbf{w}_r}(x) = b , [ \mathfrak D_0(x) ] = [ D], x \in \Omega_P,\forall P \in \mathcal{S}_K \} ,
\]
where the finite scaling divisor $\mathfrak D_0(x)$ is defined by
\begin{equation}
 \mathfrak D_0(x)
 =
 \sum_{P\ne P_\infty}
 \min_{1\le i\le r}
 \left\lfloor
   \frac{v_P(g_i)}{q^i-1}
 \right\rfloor P.
 \label{eq:Phillips-D0}
\end{equation}
Let $G:=\operatorname{Pic}(\mathcal{O}_{K,P_\infty})$. The image of \([\mathfrak D_0(x)]\in G\) in
\(\Cl_S(K)\) is the inverse of the \(S\)-Drinfeld class
\(\overline{\mathfrak a}_{\phi/K}\).

For a fixed class \([D]\in G\), the proof of
\cite[Theorem~4.1.1]{Phillips} gives $M(D,b)=0$ unless $b\equiv-\deg(D)\pmod{d_\infty}$.
When the congruence is satisfied, the same proof gives the class-by-class main term
\begin{equation}
 M(D,b)
 \sim
 \frac{\kappa_r}{h_K}Q^{B_r b}
 =
 \frac{q-1}
 {(Q-1)Q^{r(g-1)}\zeta_K(B_r)}
 Q^{B_r b}.
 \label{eq:one-Pic-class}
\end{equation}

We now pass from \(G\) to the \(S\)-class group.  Recall that
our distinguished \(P_\infty\) is a chosen place above
\(\infty\).  Thus \(S-\{P_\infty\}\) contains both the remaining
places above \(\infty\), if there are any, and any additional finite
places included in \(S\).  Let
\[
 H
 :=
 \left\langle
   [P]:P\in S-\{P_\infty\}
 \right\rangle
 \subseteq G.
\]
Then $G/H\simeq\Cl_S(K)$, $|G|=h_Kd_\infty$, and $|H|=h_Kd_\infty/h_{K,S}$. Put $\delta=\gcd\{d_P:P\in S\}$.
Under the degree map \(G\to\mathbb Z/d_\infty\mathbb Z\),
\[
 \deg(H)
 =
 \left\langle
  d_P\bmod d_\infty:
  P\in S-\{P_\infty\}
 \right\rangle
 =
 \delta\mathbb Z/d_\infty\mathbb Z.
\]
Therefore 
\begin{equation}
 \left|\ker\bigl(\deg|_H\bigr)\right|
 =
 \frac{|H|}{d_\infty/\delta}
 =
 \frac{h_K\delta}{h_{K,S}}.
 \label{eq:H-degree-kernel}
\end{equation}

Indeed, quotienting the degree
map on \(G\) by \(H\) gives
\begin{equation}
 \deg_S:\Cl_S(K)=G/H
 \longrightarrow
 \frac{\mathbb Z/d_\infty\mathbb Z}{\deg(H)}
 \simeq \mathbb Z/\delta\mathbb Z.
 \label{eq:degS-map}
\end{equation}
Since \(\deg:G\to\mathbb Z/d_\infty\mathbb Z\) is surjective,
\(\deg_S\) is also surjective.  Hence $\delta\mid h_{K,S}$.

Fix \(\mathfrak C\in\Cl_S(K)\).  The fiber of \(G\to\Cl_S(K)\)
above \(\mathfrak C^{-1}\) is a coset of \(H\).  By equation 
\eqref{eq:H-degree-kernel}, the number of classes in this fiber whose
degree is congruent to \(-b\) modulo \(d_\infty\) is
\[
 \begin{cases}
 \displaystyle\frac{h_K\delta}{h_{K,S}},
 &
 b\equiv\deg_S(\mathfrak C)\pmod{\delta},\\[3mm]
 0,
 &
 b\not\equiv\deg_S(\mathfrak C)\pmod{\delta}.
 \end{cases}
\]

Moreover, for a shell with fixed height \(b\) large enough, the \(S\)-classes that occur
are exactly the fiber $\deg_S^{-1}(b\bmod\delta)$,
which has cardinality
\begin{equation}
 \#\{\mathfrak C\in\Cl_S(K):
 b\equiv\deg_S(\mathfrak C)\pmod\delta\}
 =\frac{h_{K,S}}{\delta}.
 \label{eq:number-occurring-S-classes}
\end{equation}
Therefore, one should not distribute a fixed height shell uniformly among all \(h_{K,S}\)
classes, since only \(h_{K,S}/\delta\)
of them actually occur in that shell.

Let $N_{r,S}^{\mathrm{iso}}(\mathfrak C,b) := \#\{[\phi]_K: \operatorname{rank}(\phi)=r,\operatorname{ht}_{\mathbf w_r}(\phi)=b,\overline{\mathfrak a}_{\phi/K}=\mathfrak C \}$.
Combining equations \eqref{eq:one-Pic-class} and
\eqref{eq:H-degree-kernel}, for $b\equiv\deg_S(\mathfrak C)\pmod\delta$ we obtain
\[
 N_{r,S}^{\mathrm{iso}}(\mathfrak C,b)
 \sim
 \frac{h_K\delta}{h_{K,S}}
 \frac{\kappa_r}{h_K}
 Q^{B_r b}
 \label{eq:fixed-S-class-count}
\]
If \(b\not\equiv\deg_S(\mathfrak C)\pmod\delta\), then $N_{r,S}^{\mathrm{iso}}(\mathfrak C,b)=0$.
Summing up the preceding discussion, we arrive at the following theorem.

\begin{theorem}
\label{thm:isomorphism-class-distribution}
Retain the setting of this section, let \(r\ge2\), put
\(B_r=\sum_{i=1}^r(q^i-1)\), and let
\(\delta=\gcd\{d_P:P\in S\}\).  Let
\(\deg_S:\Cl_S(K)\to\mathbb Z/\delta\mathbb Z\) be the surjective degree map
defined in \eqref{eq:degS-map}.  Then the following assertions hold.

\begin{enumerate}
\item The number of \(K\)-isomorphism classes of rank \(r\) Drinfeld modules
of weighted height \(b\) satisfies
\[
 N_r^{\mathrm{iso}}(b)
 =
 \kappa_r Q^{B_r b}
 +
 \begin{cases}
   O(Q^b b),& r=2\text{ and }d_\infty=1,\\
   O\!\left(Q^{\,b(B_r-(q-1)/d_\infty)}\right),&\text{otherwise},
 \end{cases}
\]
where
\[
 \kappa_r
 =
 \frac{h_K(q-1)}
 {\zeta_K(B_r)\,Q^{r(g-1)}(Q-1)}.
\]

\item Fix \(\mathfrak C\in\Cl_S(K)\).  If
\(b\not\equiv\deg_S(\mathfrak C)\pmod\delta\), then
\(N_{r,S}^{\mathrm{iso}}(\mathfrak C,b)=0\).  If
\(b\equiv\deg_S(\mathfrak C)\pmod\delta\), then
\[
 N_{r,S}^{\mathrm{iso}}(\mathfrak C,b)
 \sim
 \frac{\delta}{h_{K,S}}\,
 \kappa_r Q^{B_r b}.
\]
Consequently, the asymptotic isomorphism-class density of the class $\mathfrak C$ is $\delta / h_{K,S}$.

\end{enumerate}
\end{theorem}

\begin{remark}
\label{rem:elliptic-bekyel-comparison}
Using the idea of \cite{Phillips26} and counting points in the weighted projective stack over number fields, for a number field $F$, we can also count the number of isomorphism classes of elliptic curves over $F$ with bounded height and compute the asymptotic density of isomorphism classes of elliptic curves over $F$ admitting global minimal Weierstrass equation. In particular, we could obtain a uniform distribution in this case, different from the one obtained by Bekyel (cf. \cite[Theorem 1, Section 4]{Bekyel}). We defer the precise formulation to the interested reader.
\end{remark}

\end{document}